\documentclass[leqno,12pt]{article}
\usepackage{amssymb,amsfonts}
\usepackage{amsmath,latexsym}

\newcommand{\bepr}{{\em Proof} } 
\newcommand{\enpr}{\hfill \rule{.5em}{.5em}}

\newcommand{\R}{{\mathbb R}}
\newcommand{\Sb}{{\mathbb S}}

\newcommand{\A}{{\mathbb A}}

\newcommand{\M}{{\mathbb M}}

\def\Xint#1{\mathchoice
{\XXint\displaystyle\textstyle{#1}}%
{\XXint\textstyle\scriptstyle{#1}}%
{\XXint\scriptstyle\scriptscriptstyle{#1}}%
{\XXint\scriptscriptstyle\scriptscriptstyle{#1}}%
\!\int}
\def\XXint#1#2#3{{\setbox0=\hbox{$#1{#2#3}{\int}$ }
\vcenter{\hbox{$#2#3$ }}\kern-.6\wd0}}

\newtheorem{defin}{Definition}[section] 
\newtheorem{prop}{Proposition}[section] 
\newtheorem{thm}{Theorem}[section] 
\newtheorem{lemma}{Lemma}[section]

\begin{document}

\title{Space-time estimates for gases subject to gravity~; \\ Stability of white dwarfs}

\author{Denis Serre}

\date{\today}

\maketitle

\begin{abstract}
We consider two models of gravitating polytropic gas, with adiabatic constant $\gamma\ge\frac43$\,. In the first one, the gravitational field is given and uniform. The domain is either bounded, or is a flat slab of finite height.

In the second situation, the gravitational force is induced by the gas itself. It therefore applies to astrophysical bodies, such as gas giant planets, stars or white dwarfs.

Using appropriate versions of Compensated Integrability, we establish {\em a priori} estimates of a space-time integral. The bounds are given in terms of the total mass and energy of the gas, as well as the gravitational constant. If $\gamma>\frac43$\,, the domain of integration involves a characteristic time of the flow. In the limit case $\gamma=\frac43$\,, we show that the body cannot remain localized in space if its mass is smaller than a critical one. The latter result yields a lower bound of the mass of white dwarfs in the heavy regime.
\end{abstract}

\bigskip

\centerline{\em To Alberto Bressan, with admiration}

\bigskip



\paragraph{Notations.} 
The space dimension is always $d$, the space-time dimension being $n=1+d$. The full independent variable is $x=(t,y)$. The Lebesgue measure of dimension $d$, if considered on a slice $t=T$, is ${\cal L}_d$. The $L^q$-norms $\|\cdot\|_q$ are taken with respect to the space variable, at fixed time $t$. The norm $\|\cdot\|_{{\cal M}(D)}$ is the total mass -- the ``total variation'' in some terminology -- of (possibly vector-valued) finite measures over a Borel set $D\subset\R^n$ (either an open set or its boundary). If $S$ is an $n\times n$ tensor, then ${\rm Div}\,S$ is the (vector-valued) row-wise divergence
$$({\rm Div}\,S)_i=\sum_{j=0}^d\partial_js_{ij}.$$
Universal, dimensionless constants, which do not depend upon the data, occur in a succession of inequalities. They are denoted $c$, sometimes $c_n$, $c(n)$ or $c(\gamma)$ to make clear that they depend upon the dimension and/or the adiabatic constant $\gamma$. They may differ from an inequality to another one.

Let $I$ be a finite interval; if $t\mapsto f(t)$ is integrable over $I$, its mean value is
$$\Xint-_If(t)\,dt=\frac1{|I|}\int_If(t)\,dt.$$

\section{Introduction and main results}

Compensated Integrability (C.I.), a tool from functional analysis, has been elaborated in the last decade. It applies to positive $n\times n$ symmetric tensors $S$ whose row-wise divergence is controlled in the space of finite measures. A paradigmatic example is that of the mass-momentum tensor of an inviscid gas in space dimension $d$ (obviously, $n=1+d$),
\begin{equation}
\label{eq:mmtsr}
\M=\begin{pmatrix} \rho & \rho u^T \\ \rho u & \rho u\otimes u+pI_d \end{pmatrix},
\end{equation}
whose time-space divergence is $\binom0F$, where $F$ is the force applied to the gas. 

The central result of C.I. in $n$ independent variables is an estimate of the well-defined measure $(\det S)^{\frac1n}$ in $L^{\frac n{n-1}}$, an enhanced integrability property. Let us give a classical example, that of a gas evolving in the physical domain $\R^d$ (no boundary), with finite mass $M$ and finite mechanical energy $E(t)\le E$ (say $E=E(0)$)~; in  absence of external force, C.I. yields the Strichartz-like estimate
\begin{equation}
\label{eq:classic}
\int_0^{+\infty}dt\int_{\R^d}\rho^{\frac1d}p\,dy\le c_dM^{\frac1d}\sqrt{ME\,}\,.
\end{equation}

When considering more realistic situations, the infinite time interval occuring in (\ref{eq:classic}) must be replaced by a finite one, whose length is a characteristic time $T_f$ of the flow. This happens in particular if we expect that the gas tends to a non trivial steady state as $t\to+\infty$, for which the space integral involved in (\ref{eq:classic}) tends to a positive number. This occurs whenever the physical domain is bounded by an impermeable wall, see \cite{Ser_JFA} or Chapter 13 of \cite{Ser_LNM}. 

We explore here another instance, that where the gas is subject to gravity. For technical reasons, related to the use of the energy estimate, we limit ourselves to an ideal gas, in a polytropic context: for some constant $\gamma>1$, which depends upon the nature of the gas, and another constant $\chi>0$ which depends upon the physical units, the pressure is given by the equation of state
\begin{equation}
\label{eq:gam}
p=\chi\rho^\gamma.
\end{equation}
Recall that $\gamma$ is called the ``adiabatic constant'', or the ``heat capacity ratio''. For instance, a monatomic  gas such as He has $\gamma=1+\frac 2d$ ($\frac53$ in our real world). The physical dimension of $\chi$ is $L^2T^{-2}(ML^{-d})^{1-\gamma}$.

\bigskip

Our approach is two-fold. In a first instance, we consider a uniform, external gravity force, say the Earth gravitational field in a laboratory. The physical domain $\Omega\subset\R^d$ is bounded, or has finite height. Denoting $g$ the intensity of gravity, the governing Euler system is
\begin{eqnarray}
\label{eq:cmas}
\partial_t\rho+{\rm div}_y(\rho u) & = & 0, \\
\label{eq:cmom}
\partial_t(\rho u)+{\rm Div}_y(\rho u\otimes u)+\nabla_yp & = & g\rho\omega,
\end{eqnarray}
where $\omega\in\Sb_{d-1}$ is the downward vertical direction. The system is completed with the boundary condition
\begin{equation}
\label{eq:bcbdd}
u\cdot\vec n\equiv0,
\end{equation}
where $\vec n$ is the outward unit normal vector to $\partial\Omega$. The mechanical energy is made of three contributions (kinetic, internal, potential)
$$E[\rho,u](t)=\int_\Omega\left(\frac12\rho|u|^2+\rho e-g\rho\,\omega\cdot y\right)\,dy.$$
Mind that this definition is coordinate-dependent; to avoid any ambiguity, we choose a reference frame in which $\inf_\Omega\omega\cdot y=0$. Then $h(\Omega):=\sup_\Omega\omega\cdot y$ is the ``height'' of the domain.

For classical solutions (reversible motions) of (\ref{eq:cmas},\ref{eq:cmom}), the energy remains constant as time evolves.
When the flow is not that smooth we say that it is {\em admissible} if $t\mapsto E[\rho,u](t)$ is a non-increasing function, and we denote $E$ its initial value. 
Denoting $R(\Omega)$ the maximal distance from which the projection of any point $y\in\Omega$ onto the boundary $\partial\Omega$ is unique,
and $\kappa(\Omega)=R(\Omega)^{-1}$, we define the characteristic time of the flow
\begin{equation}
\label{eq:Tfuni}
T_f:=\frac{\sqrt{M(E+gMh(\Omega))\,}}{gM+\kappa(\Omega)(E+gMh(\Omega))}\,.
\end{equation}
Then we prove
\begin{thm}
\label{th:uni}
Let $\Omega\subset\R^d$ be either a bounded open domain with $C^2$-boundary, or be a horizontal (with respect to the direction of gravity) slab. Consider an admissible flow of (\ref{eq:cmas},\ref{eq:cmom},\ref{eq:bcbdd}) in $\Omega$, obeying the $\gamma$-law (\ref{eq:gam}), with finite mass and energy. Define its characteristic time by (\ref{eq:Tfuni}). Then there holds
\begin{equation}
\label{eq:estuni}
\sup_{\tau>0}\int_\tau^{\tau+T_f}dt\int_\Omega\rho^{\frac1d}p\,dy\le c(d,\gamma)M^{\frac1d}\sqrt{M(E+gMh(\Omega))\,}.
\end{equation}
\end{thm}

Equivalently, the space integral is bounded in average, over time scale $T_f$~:
$$\sup_{\tau>0}\Xint-_\tau^{\tau+T_f}dt\int_\Omega\rho^{\frac1d}p\,dy\le c(d,\gamma)M^{\frac1d}(gM+\kappa(\Omega)(E+gMh(\Omega))).$$
Observe that since $(\gamma-1)\rho e=p$, (\ref{eq:estuni}) prevents the energy of the gas to concentrate on too small subsets.

\bigskip

Our second problem is that of a self-gravitating gas, governed by the Euler--Poisson system, formed by (\ref{eq:cmas}) and
\begin{equation}
\label{eq:balmom}
\partial_t(\rho u)+{\rm Div}_y(\rho u\otimes u)+\nabla_yp =\rho\nabla_y\phi.
\end{equation}
The potential $\phi$ is given by Newton's law
\begin{equation}
\label{eq:potG}
\phi(y)=G\int_{\R^3}\frac{\rho(z)}{|z-y|}\,dz
\end{equation}
where $G>0$ is the gravitational constant. The physical domain is now the whole space\footnote{In a general $d$-dimensional space, the kernel used to define $\phi$ is harmonic away from the origin.} $\R^3$, but still, the total mass is finite. 

Here again, the energy of the system is three-fold, consisting in a kinetic part, an internal part and a self-interactive part:
$$E[\rho,u](t)=\int_{\R^3}\left(\frac12\rho|u|^2+\rho e\right)\,dy-\frac G2\iint_{\R^3\times\R^3}\frac{\rho(y)\rho(z)}{|z-y|}\,dy\,dz.$$
Admissible flows are defined the same way as above.

Our first result below is limited to gases for which $\gamma\ge\frac32$\,. On the one hand, in order to exploit the energy estimate, we wish that the internal energy dominates the gravitational contribution -- and therefore prevents the body from gravitational collapse, -- a property which requires in general $\gamma>\frac43$\,; see Proposition \ref{p:estGrho} below. It ensures that the auxiliary quantity $F$ defined in (\ref{eq:defF}) is non-negative. On the other hand, in order to use C.I., we need to control the $L^1$-norm of the force $\rho\nabla_y\phi$ in terms of the internal energy, and this raises the threshold to $\frac32$\,.
The following statement involves auxiliary parameters
$$\beta=\frac1{3(\gamma-1)}\,,\qquad \lambda=\frac{4\gamma-6}{3(\gamma-1)}\,.$$
\begin{thm}[$\gamma\ge\frac32.$]\label{th:self}
Let $(\rho,u)$ be an admissible flow for the Euler-Poisson system (\ref{eq:cmas},\ref{eq:balmom}), with finite total mass $M$ and energy ($E(t)\le E<+\infty$ for all $t>0$). Define the characteristic time of the flow
\begin{equation}
\label{eq:defF}
T_f=\frac{\sqrt{MF\,}}{GM^\lambda}\,\left(\frac\chi F\right)^{2\beta},\qquad
F:=E+c(n)(1-\beta)\left(\frac{GM^\alpha}{\chi^\beta}\right)^{\frac1{1-\beta}},
\end{equation}
Then  we have
\begin{equation}
\label{eq:estself}
\sup_{\tau>0} \Xint-_\tau^{\tau+T_f}dt\int_{\R^3}\rho^{\gamma+\frac13}dy\le\frac{c(n)}\chi\,GM^{\lambda+\frac13}\left(\frac F\chi\right)^{2\beta},
\end{equation}
for some universal constant $0<c(n)<+\infty$.
\end{thm}

\bigskip

The estimate (\ref{eq:estself}) suggests to introduce a stronger notion of flows.
\begin{defin}
Let $(\rho,u)$ be an admissible flow of  (\ref{eq:cmas},\ref{eq:balmom}) over $(0,T_{\max})\times\R^3$, with an adiabatic constant $\gamma>1$. We say that $(\rho,u)$ is {\em super-admissible} if in addition $\rho^{\gamma+\frac13}$ is integrable over $(0,T)\times\R^3$ for every $T<T_{\max}$.
\end{defin}
The qualitative property of Theorem \ref{th:self} tells us that if $\gamma\ge\frac32$\,, then admissible flows with finite mass and energy are super-admissible.

\bigskip

When lower adiabatic constants are allowed, we don't know any more whether admissibility implies super-admissibility. Nevertheless we establish for $\gamma>\frac43$\, an estimate similar to (\ref{eq:estself}), though only for super-admissible flows. The proof involves new exponents
$$a=\frac{2(6\gamma-7)}{3(3\gamma-2)}\,,\qquad b=\frac2{3\gamma-2}\,,$$
together with the same quantity $F$ as in (\ref{eq:defF}).

\begin{thm}[$\gamma>\frac43$\,.]\label{th:selfmono}
Let $(\rho,u)$ be a super-admissible flow for the Euler-Poisson system (\ref{eq:cmas},\ref{eq:balmom}), with finite total mass $M$ and energy. Define another characteristic time of the flow
$$\tau_f=\left(\frac G\chi\,M^{a+\frac13}\right)^{-\frac1{1-b}}\frac{M^{\frac13}}{\chi }\,\sqrt{MF\,}\,.$$
Then  we have
\begin{equation}
\label{eq:estmono}
\sup_{\tau>0}\Xint-_\tau^{\tau+\tau_f}dt\int_{\R^3}\rho^{\gamma+\frac13}dy\le c(\gamma)\left(\frac G\chi\,M^{a+\frac13}\right)^{\frac1{1-b}},
\end{equation}
for some universal constant $0<c(\gamma))<+\infty$.
\end{thm}

\bigskip

The situation is rather different  in the limit case $\gamma=\frac43$\,. Then a critical mass $M^*$ exists (see (\ref{eq:lowM})), such that whenever $M\le M^*$, the internal and gravitational contributions in the energy $E[\rho,u]$ sum up to a positive quantity, so that we have
$$\forall t\ge0,\qquad \int_{\R^3}\frac12\,\rho|u|^2dy\le E.$$
The following statement involves a second critical mass $M_*$, defined in (\ref{eq:lowerM}). The constant $C_4'$ below occurs in the functional inequality (\ref{eq:FIhom}).
\begin{thm}[$\gamma=\frac43$\,.]\label{th:selfqt}
Let $(\rho,u)$ be a super-admissible flow for the Euler-Poisson system (\ref{eq:cmas},\ref{eq:balmom}) over $(0,T_{\max})\times\R^3$, with $\gamma=\frac43$\,. Assume finite energy, and that the total mass is sub-critical: $M<\min\{M_*,M^*\}$.

Then there holds
\begin{equation}\label{eq:qtdisp}
\int_0^{T_{\max}}dt\int_{\R^3}\rho^{\frac53}dy\le \frac{2^{\frac{11}6}C_4'}{\chi}\,\cdot\,\frac{M^{\frac13}\sqrt{ME\,}}{1-(M/M_*)^{\frac23}}\,.
\end{equation}
In particular, if the flow is globally defined, then
$$\int_0^{+\infty}dt\int_{\R^3}\rho^{\frac53}dy<+\infty.$$
\end{thm}

\bigskip

\paragraph{Discussion.} 
In astrophysics one encounters, with good approximation, mainly two values of $\gamma$. On the one hand $\frac53$ applies to fully convective star cores, brown dwarfs, giant gaseous planets (Jupiter, Saturn), low mass white dwarfs (non-relativistic degenerate matter) and to hypothetical Helium giant planets (monatomic gas). On the other hand the value $\frac43$ is relevant for white dwarfs of higher mass (relativistic degenerate matter, \cite{Cha}) and the radiation zone of the main-sequence stars (like the Sun, \cite{Edd}). For neutron stars, $\gamma$ is not well known but is estimated between $2$ and $3$, a rather high value. 

The significance of Theorem \ref{th:selfqt} is that bodies with $\gamma=\frac43$ need a sufficiently large mass to keep confined. If $M$ is too low ($M<M_*,M^*$ in our theorem), then the function
$${\cal I}(t):=\int_{\R^3}\rho^{\frac53}dy$$
is integrable in time at $+\infty$. Since the mass $M=\int\rho\,dy$ is conserved, this implies that the diameter $d(t)$ of the body increases beyond any limit~; more precisely
$$\int^{+\infty}\frac{dt}{d(t)^{\frac65}}<+\infty.$$ 
In practice, for white dwarfs, this means that the ``star'' falls back into the small-density regime where $\gamma=\frac53$\,. Our result somehow completes that of \cite{Cha}, Chandrasekhar's mass being an upper bound for heavy white dwarfs. Mind that we do not discuss the transition between the low/high mass regimes.

At last, we notice that our characteristic masses $M_*,M^*$ depend upon the nature of the body through the paramater $\chi$. Their value must vary, whether we consider the somewhat thermal pressure of a plasma in the radiation zone of stars, or the degeneracy pressure of the bath of electrons in a white dwarf. Our proof gives lower bounds
$$M^*\ge m^*:=\frac{3\sqrt{6\pi}}{16}\left(\frac\chi G\right)^{\frac32} ,\qquad M_*\ge m_*:=\frac{3\sqrt3}{4\pi} \left(\frac\chi G\right)^{\frac32}.$$
Notice that $m^*/m_*=(\pi/2)^{\frac32}$ and thus $m^*>m_*$. We suspect that $M^*$ is larger than $M_*$ as well.

For bodies with $\gamma>\frac43$\,, our theorems \ref{th:self} and \ref{th:selfmono} involve two distinct, independent characteristic times. This is possible because we dispose of four dimensional parameters $M,E,G$ and $\chi$, and there are only three physical dimensions L, M and T. 

\subsection{More about white dwarfs}

\paragraph{Caveat.} This paragraph does not pretend to originality. Instead, we wish to familiarize the mathematician reader with a well-established physical theory. 

\bigskip

In the core of stars from the principal sequence, the nuclear fusion burns hydrogen and helium, producing heavier elements such as carbon and oxygen. When (almost) all fuel is consumed, and if the mass is not high enough to ignate the fusion of the products, then there remains a dense object called a white dwarf. The body concentrates the mass of a Sun or so into an Earth-size volume~; its density exceeds a ton per cubic centimeter. Radiating the residual energy of its parent star, it cools rather slowly, on a scale of $10^{10}$ years.

In a white dwarf, the matter degenerates because of the very dense packing. The distance between nearby nuclei is smaller than Bohr's radius, thus shorter than the normal electron orbitals. The nuclei and the electrons, being no longer bound, form a plasma. The thermal pressure is way too weak to balance the gravitational force. What maintains the white dwarf in a stable state is the electron pressure degeneracy, which follows at this scale from the Pauli exclusion principle, to which fermions are submitted .

The electron degeneracy pressure $p_e$ does not depend on the temperature, but only upon the electron density. When the body is locally at electric equilibrium, this amounts to saying that $p_e$ depends only on the mass density $\rho$ of the nuclei. It is therefore meaningful to consider a barotropic equation of state $p_e=p(\rho)$.

Two regimes are possible. If the mass of the dwarf is large enough, then the electron are extremely localized. Because of the uncertainty principle, this implies that the standard deviation of their momenta is extremely high. Since their mass is outstandingly small, this implies relativistic velocities. Then the Fermi-Dirac statistics yields a polytropic equation of state with adiabatic exponent $\gamma=\frac43$\,. If instead the mass of the object is moderate, then the statistics gives another polytropic law, with $\gamma=\frac53$\,.

\subsection{Plasma models}

Notice that, the degenerate matter being a plasma, a more realistic model of white dwarfs involves a density $f(t,y,v)\ge0$ of nuclei depending on the particle velocity too. This function satisfies the Vlasov equation
\begin{equation}
\label{eq:Vlas}
(\partial_t+v\cdot\nabla_y)f+\left(\nabla_y\phi-\frac1\rho\,\nabla_yp_e\right)\cdot\nabla_vf=0.
\end{equation}
The corresponding macroscopic density and momentum are defined by
$$\rho(t,y)=\int_{\R^3}f(t,y,v)\,dv,\qquad (\rho u)(t,y)=\int_{\R^3}f(t,y,v)v\,dv.$$
Integrating in the velocity variable, one recovers classically the conservation law of mass (\ref{eq:cmas}), and a balance law for the momentum, which replaces (\ref{eq:balmom}):
$$\partial_t(\rho u)+{\rm Div}_y\int_{\R^3}fv\otimes v\,dv+\nabla_yp_e=\rho\nabla_y\phi.$$
This yields a small change in the definition of the mass-momentum tensor, which remains positive but becomes
$$\M=\begin{pmatrix} \rho & \rho u^T \\ \rho u & \int_{\R^3}fv\otimes v\,dv+p_eI_3 \end{pmatrix}.$$
Because of the inequality\footnote{The difference between both sides involves the thermal pressure.}
$$\det\M\ge \rho p_e^3,$$
all the calculation made in the proofs are correct {\em mutatis mutandis}. Therefore the theorems \ref{th:self} to \ref{th:selfqt} apply to the (super-)admissible flows of (\ref{eq:cmas},\ref{eq:Vlas}) as well.

\bigskip

\paragraph{Plan of the paper.}

Theorems \ref{th:uni} to  \ref{th:selfqt} are proven in Sections \ref{s:uni} to \ref{s:wd}, respectively. The preliminary Section \ref{s:CI} recalls the statements from C.I. that are used in the proofs. We give them in their most recent form, described in our monograph \cite{Ser_LNM}. For the reader's convenience, we also refer to the original papers whom they come from.

\bigskip

\paragraph{Warning.} This paper is not about the existence of the admissible or super-admissible flows considered in the theorems above. Whether these exist for suitable initial data is a rather different, widely open question.

\section{Facts from Compensated Integrability}\label{s:CI}

At its origin \cite{Ser_IHP}, Compensated Integrability is a statement about positive semi-definite symmetric tensors $S$ over $\R^n$. Assuming that the entries are finite measures, and the coordinates of the row-wise divergence ${\rm Div}\,S$ are so, it says that the well-defined measure $(\det S)^{\frac1n}$ actually belongs to $L^{\frac n{n-1}}(\R^n)$. This qualitative result is associated with a quantitative one, a Functional Inequality
\begin{equation}
\label{eq:FIRn}
\int_{\R^n}(\det S)^{\frac1{n-1}}dx\le C_n\|{\rm Div}\,S\|_{\cal M}^{\frac n{n-1}}.
\end{equation}
The optimal constant $C_n$ above is known. It is achieved when $S(x)={\bf 1}_B(x)I_n$ and $B$ is ball, 
$$C_n=({\rm area}(\partial B))^{-\frac n{n-1}}{\rm Vol}(B).$$

The result above was recently extended to the case of bounded domains $U\subset\R^n$ with $C^2$-boundary. The outer unit normal at $x\in\partial U$ is denoted $\nu(x)$, or simply $\nu$. If ${\rm Div}\,S$ is a (vector-valued) finite measure, then one defines by duality (see \cite{Tem} for the $L^2$-context, or \cite{Ser_LNM}, Section 1.2) a normal trace $\gamma_\nu S$ along the boundary $\partial U$, by
$$(\gamma_\nu S)_i=\left(\gamma_\nu S_{i\bullet}\right),\qquad i=1,\ldots,n.$$
This vector-valued distribution is {\em a priori} of order $-1$. We distinguish its scalar normal component $\nu\cdot\gamma_\nu S$ from its tangential component
$$\gamma_\nu^\tau S=\gamma_\nu S-(\nu\cdot\gamma_\nu S)\nu.$$

A preliminar version of the following statement, where the boundary was assumed of class $C^3$, appeared in \cite{Ser_JFA}.
\begin{thm}[Theorem 8.2 of \cite{Ser_LNM}.]\label{th:CIbdd}
Let $U\subset\R^n$ be open, bounded with $C^2$-boundary. Let $S$ be a positive semi-definite symmetric tensor over $U$, such that
\begin{itemize}
\item $S$ is positive semi-definite: for every $\xi\in\R^n$, the measure $\sum_{i,j}\xi_i\xi_js_{ij}$ is non-negative,
\item ${\rm Div}\,S$ is a (vector-valued) finite measure,
\item the tangent-normal trace $\gamma_\nu^\tau S$ is a (vector-valued)  finite measure over $\partial U$.
\end{itemize}
Then the well-defined non-negative measure $(\det S)^{\frac1n}$ actually belongs to $L^{\frac n{n-1}}(U)$.  In addition, there is a functional inequality
\begin{equation}\tag{FI-bdd}\label{eq:FIbdd}
\int_U(\det S)^{\frac1{n-1}}dx\le c_n\left(\|{\rm Div}\,S\|_{{\cal M}(U)}+\|\gamma_\nu^\tau S\|_{{\cal M}(\partial U)}+\kappa(U)\|S\|_{{\cal M}(U)}\right)^{\frac n{n-1}}.
\end{equation}
\end{thm}

Another version of this theorem was established when $U=\R\times\Omega$ is cylindrical instead, with a bounded section $\Omega\subset\R^d$ (therefore $n=1+d$ and $\frac1{n-1}=\frac1d$). It is useful when a time variable is at stake~; then we decompose $x=(t,y)$ with $y\in\Omega$.
\begin{thm}[Theorem 8.3 of \cite{Ser_LNM}.]\label{th:CIcyl}
Let us form $U=\R\times\Omega$, where $\Omega\subset\R^d$ is open, bounded with a $C^2$-boundary.
Let $S$ be as above, such that
\begin{itemize}
\item $S$ is positive semi-definite: for every $\xi\in\R^n$, the measure $\sum_{i,j}\xi_i\xi_js_{ij}$ is non-negative,
\item ${\rm Div}_{t,y}S$ is a finite measure,
\item the tangent-normal trace $\gamma_\nu^\tau S$ is a finite measure over $\partial U$ (remark that $\nu=\binom0{\vec n}$ where $\vec n$ is the unit outward normal to $\partial\Omega$).
\end{itemize}
Then the well-defined non-negative measure $(\det S)^{\frac1n}$ actually belongs to $L^{\frac n{n-1}}(U)$.  In addition, there is a functional inequality
\begin{equation}\tag{FI-cyl}\label{eq:FIcyl}
\int_\R dt\int_\Omega(\det S)^{\frac1d}dy\le c_n\left(\|{\rm Div}\,S\|_{{\cal M}(U)}+\|\gamma_\nu^\tau S\|_{{\cal M}(\partial U)}+\kappa(\Omega)\|S_{yy}\|_{{\cal M}(U)}\right)^{1+\frac1d},
\end{equation}
in terms of the block decomposition
$$S=\begin{pmatrix} s_{tt} & S_{ty} \\ S_{yt} & S_{yy} \end{pmatrix}.$$
\end{thm}

Theorem \ref{th:CIcyl} naturally extends to the case where $\Omega$ is itself the product of a linear space and a bounded domain; see Remark 8.1 in \cite{Ser_LNM}. In the next section, we shall use this version in the case where $\Omega$ is a slab $(0,h)\times\R^{d-1}$, noticing that $\kappa(\Omega)=\frac2h$ and $h(\Omega)=h$.

\bigskip

The next result which we wish to recall is a homogeneous version of C.I. for time-dependent problems. A preliminary version (Theorem 2.3 of \cite{Ser_Prague}) dealt with tensors over $(0,T)\times\R^d$. The one below follows immediately from (\ref{eq:FIRn}) and a scaling argument.
\begin{thm}\label{th:hom}
Let $S$  be a positive semi-definite symmetric tensor over $\R^{1+d}$, such that
\begin{itemize}
\item $S$ is positive semi-definite,
\item ${\rm Div}\,S$ is a finite measure.
\end{itemize}
Then the functional inequality
\begin{equation}\tag{FI-hom}\label{eq:FIhom}
\int_\R dt\int_{\R^d}(\det S)^{\frac1d}dy\le C'_n\|{\rm Div}\,S_{y\bullet}\|_{\cal M}\|{\rm Div}\,S_{t\bullet}\|_{\cal M}^{\frac1d}
\end{equation}
holds true. Hereabove, $S_{t\bullet}$ is the first column of $S$ and $S_{y\bullet}$ is the remaining $n\times d$ block.

The sharp constant in (\ref{eq:FIhom}) satifies 
\begin{equation}
\label{eq:Cprmn}
C'_n\le C_n\frac{n^{\frac n{n-1}}}{n-1}=\frac1{(n-1)({\rm Vol}(B_n))^{\frac1{n-1}}}\,,
\end{equation}
where $B_n$ is the unit ball.
\end{thm}

\section{Gas flow in a uniform gravity field}\label{s:uni}

Consider an admissible flow of (\ref{eq:cmas},\ref{eq:cmom},\ref{eq:bcbdd}). The mass-momentum tensor $\M$ defined in (\ref{eq:mmtsr}) satisfies
$${\rm Div}_{t,y}\M=\binom0{g\rho\,\omega}$$
Notice that $\M$ is symmetric, positive semi-definite, and $\det \M=\rho p^d$.

Choosing an arbitrary time horizon $T>0$, we form the auxiliary tensor over $\R\times\Omega$
$$\A(t,y):=\left\{\begin{array}{lcr}
\M(t,y) & \hbox{if} & t\in(0,T), \\ 0_{1+d} & & \hbox{otherwise.}
\end{array}\right.$$
We have
$${\rm Div}_{t,y}\A=\binom0{g\rho\,\omega}\,{\bf1}_{0<t<T}+\binom\rho{\rho u}\,\left.{\cal L}_d\right|_{t=T}-\binom\rho{\rho u}\,\left.{\cal L}_d\right|_{t=0}.$$
In order to apply (\ref{eq:FIcyl}), we first notice that, thanks to the Cauchy-Schwarz inequality, the mass of the last two terms is bounded by 
$$2M+\left(M\int_\Omega\rho|u|^2(T,y)dy\right)^{\frac12}+\left(M\int_\Omega\rho|u|^2(0,y)dy\right)^{\frac12}.$$
In terms of the energy, we have
\begin{equation}
\label{eq:bdrhouu}
\forall t>0, \qquad
\int_\Omega\rho|u|^2(t,y)dy\le2\left(E(t)+g\int_\Omega\rho\omega\cdot y\,dy\right)\le2(E+gMh(\Omega)).
\end{equation}
We infer
\begin{eqnarray*}
\|{\rm Div}_{t,y}\A\|_{{\cal M}(\R\times\Omega)} & \le & \int_0^T\|g\rho(t,\cdot)\|_{{\cal M}(\Omega)}dt+2M+2\sqrt{2M(E+gMh(\Omega))} \\
& & = gTM+2M+2\sqrt{2M(E+gMh(\Omega))}.
\end{eqnarray*}
On the other hand $\A_{yy}$ is the lower-right block $\rho u\otimes u+pI_d$, restricted to $(0,T)\times\Omega$. Its mass is
$$\int_0^Tdt\int_\Omega(\rho|u|^2+\frac1{\gamma-1}\rho e)\,dy,$$
which can be bounded as above by
$$\|\A_{yy}\|_{{\cal M}(\R\times\Omega)}\le2T\max\{2,\frac1{\gamma-1}\}\,(E+gMh(\Omega)).$$
The last contribution in the functional inequality is that of $\gamma_\nu^\tau\A$. However, as observed in \cite{Ser_JFA}, this vanishes identically because of the slip boundary condition (\ref{eq:bcbdd}). We infer therefore from (\ref{eq:FIcyl}) the inequality
\begin{eqnarray}
\nonumber
\int_0^Tdt\int_\Omega\rho^{\frac1d}p\,dy & \le &  c(d,\gamma)\left[M+gMT+\sqrt{M(E+gMh(\Omega))\,}\right. \\
\label{eq:nonhom}
& & \left.+\kappa(\Omega)T(E+gMh(\Omega))\right]^{1+\frac1d}.
\end{eqnarray}

The estimate above is not yet satisfactory, because it lacks homogeneity in terms of physical units of mass, length and time. We remedy to this flaw by using the scaling argument (see \cite{Ser_LNM}, Chapter 9). Whenever $(\rho,u)$ is a flow with parameters\footnote{The dimensionless parameter $\gamma$ is kept fixed, as it characterizes the nature of the gas.} $g$ and $\chi$ in coordinates $(t,y)$, and $\mu>0$ is a scaling factor, then $(\rho',u')$ is another flow with parameters $g'$ and $\chi'$ in coordinates $(t',y')$, where
$$t'=\frac t\mu\,,\quad y'=y,\quad\rho'=\rho,\quad u'=\mu u,\quad g'=\mu^2g,\quad\chi'=\mu^2\chi.$$
Notice that the domain is unchanged, as well as the mass of the gas, $M'=M$. The energy becomes $E'(t')=\mu^2E(\mu t')$.
We now apply (\ref{eq:nonhom}) to the latter flow, with the time horizon $T'=T/\mu$,
\begin{eqnarray*}
\int_0^{T'}dt'\int_\Omega\rho'^{\frac1d}p'\,dy' & \le & c(d,\gamma)\left[M'+g'M'T'+\sqrt{M'(E'+g'M'h(\Omega))\,}\right. \\
& & \left.+\kappa(\Omega)T'(E'+g'M'h(\Omega))\right]^{1+\frac1d}.
\end{eqnarray*}
Going back to the original dependent/independent quantities, this amounts to a  parametrized family of inequalities for the original flow:
\begin{eqnarray*}
\forall\mu>0,\qquad \mu\int_0^Tdt\int_\Omega\rho^{\frac1d}p\,dy & \le & c(d,\gamma)\left[M+\mu gMT+\mu\sqrt{M(E+gMh(\Omega))\,}\right. \\
& & \left.+\mu\kappa(\Omega)T(E+gMh(\Omega))\right]^{1+\frac1d}.
\end{eqnarray*}
A balanced inequality is obtained when choosing $\mu$ so that
$$\frac M\mu=gMT+\sqrt{M(E+gMh(\Omega))\,}+\kappa(\Omega)T(E+gMh(\Omega)).$$
This yields the homogeneous estimate
\begin{equation}
\label{eq:estwithT}
\int_0^Tdt\int_\Omega\rho^{\frac1d}p\,dy\le c(d,\gamma)M^{\frac1d}\left(gMT+\sqrt{M(E+gMh(\Omega))\,}+\kappa(\Omega)T(E+gMh(\Omega))\right).
\end{equation}
Notice that the latter inequality is valid if we replace $(0,T)$ by any interval $(\tau,\tau+T)$ with $\tau\ge0$, because the energy $E(t)$ is non-increasing and the mass $M$ is constant.
The latter inequality suggests to define a characteristic time for the flow,
$$T_f:=\frac{\sqrt{M(E+gMh(\Omega))\,}}{gM+\kappa(\Omega)(E+gMh(\Omega))}\,.$$
Then we obtain
$$\forall \tau>0,\qquad\int_\tau^{\tau+T_f}dt\int_\Omega\rho^{\frac1d}p\,dy\le c(d,\gamma)M^{\frac1d}\sqrt{M(E+gMh(\Omega))\,}\,.$$
Equivalently
$$\forall \tau>0,\qquad\Xint-_\tau^{\tau+T_f}dt\int_\Omega\rho^{\frac1d}p\,dy\le c(d,\gamma)M^{\frac1d}(gM+\kappa(\Omega)(E+gMh(\Omega))).$$
We have thus proved Theorem \ref{th:uni}.

\section{Self-gravitating gas (I): $\gamma\ge\frac32$}\label{s:self}

We now turn towards the $3$-dimensional situation where the gravitational force is induced by the gas itself. The force derives from the potential $\phi$ defined in (\ref{eq:potG}).

We point out that the last term in the energy $E[\rho,u]$, a double integral, has negative sign. In particular, the $L^1$-norm of $(\rho u)(t,\cdot)$ cannot be estimated directly in terms of $\sqrt{ME}$\,, as it would be in absence of gravitational force. Instead, we shall use the following observation.
\begin{prop}
\label{p:estGrho}
Assume $\gamma\ge\frac65$\,. Then we have
$$\iint_{\R^3\times\R^3}\frac{\rho(y)\rho(z)}{|z-y|}\,dy\,dz\le c\|\rho\|_{\frac65}^2\le cM^\alpha\left(\int_{\R^3}\rho^\gamma dy\right)^\beta,$$
where 
$$\alpha=\frac{5\gamma-6}{3(\gamma-1)},\qquad\beta=\frac1{3(\gamma-1)}.$$
\end{prop}

\bepr

Apply Hardy--Littlewood--Sobolev inequality in $\R^3$, to get $\|\rho*|\cdot|^{-1}\|_6\le c\|\rho\|_{\frac65}$, then use H\"older estimate with dual exponents $6$ and $\frac65$\,.

\enpr

\bigskip

Proposition \ref{p:estGrho} allows us to establish a lower bound of the energy
\begin{equation}
\label{eq:lben}
E[\rho,u]\ge \int_{\R^3}\left(\frac12\rho|u|^2+\rho e\right)\,dy-cGM^\alpha\left(\frac1\chi\int_{\R^3}\rho e dy\right)^\beta,
\end{equation}
for some universal constant $c>0$. We infer an absolute lower bound, whenever $\beta$ is less than $1$, namely when $\gamma>\frac43$\,: with Young's inequality, we obtain
\begin{equation}
\label{eq:lbE}
E[\rho,u]\ge \int_{\R^3}\left(\frac12\rho|u|^2+(1-\beta)\rho e\right)\,dy-(1-\beta)\left(\frac{cGM^\alpha}{\chi^\beta}\right)^{\frac1{1-\beta}}.
\end{equation}
This yields
\begin{equation}
\label{eq:CSG}
\|(\rho u)(t)\|_1\le \sqrt{2MF\,}\,,\qquad F:=E+(1-\beta)\left(\frac{cGM^\alpha}{\chi^\beta}\right)^{\frac1{1-\beta}},
\end{equation}
where we notice that $F$ is homogeneous to an energy.

\bigskip

The mass-momentum tensor $\M$  (same definition (\ref{eq:mmtsr})) satisfies\footnote{It is possible to incorporate the self-interaction into an extended symmetric tensor, which would now  be Divergence-free. However, this tensor is not any more positive -- because the force is attractive, -- and thus cannot be treated with C.I. See \protect\cite{Ser_JMPA}, or Chapter 10 in \protect\cite{Ser_LNM}.}
$${\rm Div}_{t,y}\M=\binom0{\rho\nabla_y\phi}.$$
Choosing a time horizon $T>0$, we form the tensor
$$\A(t,y):=\left\{\begin{array}{lcr}
\M(t,y) & \hbox{if} & t\in(0,T), \\ 0_{1+3} & & \hbox{otherwise,}
\end{array}\right.$$
defined over $\R^{1+3}$, to which we shall apply C.I. According to (\ref{eq:lbE},\ref{eq:CSG}), the entries of $\A$ are finite measures. In addition
$${\rm Div}_{t,y}\A=\binom0{\rho\nabla_y\phi}\,{\bf1}_{0<t<T}+\binom\rho{\rho u}\,\left.{\cal L}_d\right|_{t=T}-\binom\rho{\rho u}\,\left.{\cal L}_d\right|_{t=0}.$$
The last two terms in the sum above are finite measures, because of (\ref{eq:CSG}). As for the first term, H\"older and HLS inequalities give again
$$\|(\rho\nabla_y\phi)(t)\|_1\le\|\rho\|_{\frac32}\|\nabla_y\phi\|_3\le cG\|\rho\|_{\frac32}^2\le cGM^\lambda\left(\int_\Omega\rho^\gamma dy\right)^{2\beta}
\le cGM^\lambda\left(\frac F\chi\right)^{2\beta},$$
whenever $\gamma\ge\frac32$\,, with 
\begin{equation}
\label{eq:lanu}
\lambda=\frac{4\gamma-6}{3(\gamma-1)}\,.
\end{equation}

\bigskip

When applied to $\A$, (\ref{eq:FIhom}) gives
$$\int_0^Tdt\int_{\R^3}\rho^{\frac13}p\,dy\le C_4'(2M)^{\frac13}\left(\int_0^T\|(\rho\nabla_y\phi\|_1dt+\|(\rho u)(0)\|_1+\|(\rho u)(T)\|_1\right).$$
Assembling the estimates above, this gives
\begin{equation}\label{eq:compself}
\int_0^Tdt\int_{\R^3}\rho^{\gamma+\frac13}dy\le\frac c\chi\,M^{\frac13}\left(
TGM^\lambda\left(\frac F\chi\right)^{2\beta}+\sqrt{MF\,}\right).
\end{equation}
Introducing a characteristic time of the flow
$$T_f=\frac{\sqrt{MF\,}}{GM^\lambda}\,\left(\frac\chi F\right)^{2\beta},$$
we obtain an optimal (up to universal constant) estimate
$$\int_0^{T_f}dt\int_{\R^3}\rho^{\gamma+\frac13}dy\le\frac c\chi\,M^{\frac13}\sqrt{MF\,}\,.$$
This completes the proof of Theorem \ref{th:self}.

\section{Self-gravitating gas (II): $\gamma>\frac43$}\label{s:fles}

We now relax the assumption on the equation of state, from $\gamma\ge\frac32$ to $\gamma>\frac43$\,. To compensate this weakening, we assume that $\rho^{\gamma+\frac13}$ is integrable over $(0,T)\times\R^3$ for every $T<T^*$ for some $T^*\le+\infty$.

\begin{lemma}[$\gamma\ge\frac43$\,.]
Let $(\rho,u)$ be a super-admissible flow of (\ref{eq:cmas},\ref{eq:balmom}) with finite mass $M$ and energy $E$.
Then the tensor $\A$ defined in Section \ref{s:self} satisfies ${\rm Div}\,\A\in {\cal M}(\R^{1+3})$.
\end{lemma}

\bigskip

\bepr

We have to prove that $(\rho u)(T)\in L^1(\R^3)$ and $\rho\nabla_y\phi\in L^1((0,T)\times\R^3)$. The first property is (\ref{eq:CSG})~; it is true because of Proposition \ref{p:estGrho}, together with our hypothesis $\gamma>\frac43$\,.

The second one involves (see Section \ref{s:self}) the inequality
$$\|(\rho\nabla_y\phi)(t)\|_1\le cG\|\rho(t)\|_{\frac32}^2.$$
With H\"older inequality, we infer
$$\|(\rho\nabla_y\phi)(t)\|_1\le cGM^a\left(\int_{\R^3}\rho(y,t)^{\gamma+\frac13}dy\right)^b$$
for
$$a=\frac{2(6\gamma-7)}{3(3\gamma-2)}\,,\qquad b=\frac2{3\gamma-2}\,.$$
Let us point out that $b\le1$, again because of $\gamma\ge\frac43$\,. Another instance of H\"older thus gives
$$\int_0^T\|(\rho\nabla_y\phi)(t)\|_1dt\le cGM^aT^{1-b}\left(\int_0^Tdt\int_{\R^3}\rho(y,t)^{\gamma+\frac13}dy\right)^b.$$

\enpr

\bigskip

Applying C.I. in its homogeneous version, (\ref{eq:FIhom}), we therefore have, instead of (\ref{eq:compself}),
\begin{equation}\label{eq:inter}
\chi\int_0^Tdt\int_{\R^3}\rho^{\gamma+\frac13}dy\le cM^{\frac13}\left(
GM^aT^{1-b}\left(\int_0^Tdt\int_{\R^3}\rho(y,t)^{\gamma+\frac13}dy\right)^b+\sqrt{MF\,}\right).
\end{equation}
Let us now define auxiliary quantities
$$\mu=\left(\frac G\chi\,M^{a+\frac13}\right)^{\frac1{1-b}},\qquad Z:=\frac1{\mu c^{\frac1{1-b}}}\,\Xint-_0^Tdt\int_{\R^3}\rho^{\gamma+\frac13}dy,$$
where $Z$ is dimensionless.
Then (\ref{eq:inter}) becomes
$$Z\le Z^b+\frac{c'M^{\frac13}}{\chi \mu T}\,\sqrt{MF\,}\,.$$
Restricting now to $\gamma>\frac43$\,, we have $b<1$, and  the auxiliary unknown $Z$ is bounded above by the unique positive root of
$$\zeta= \zeta^b+\frac{c'M^{\frac13}}{\chi \mu T}\,\sqrt{MF\,}\,.$$
Denoting $\zeta(s)$ the positive root of $\zeta=\zeta^b+s$, we obtain the estimate
\begin{equation}
\label{eq:estZ}
Z\le\zeta\left(\frac{c'M^{\frac13}}{\chi \mu T}\,\sqrt{MF\,}\right).
\end{equation}
Remark that we have
$$\zeta(0)=1,\qquad \zeta(s)\sim s\quad\hbox{as}\quad s\to+\infty.$$

Inequality (\ref{eq:estZ}) suggests to consider another characteristic time for the self-gravitating flow
$$\tau_f=\frac{c'M^{\frac13}}{\chi \mu }\,\sqrt{MF\,}\,=c'\left(\frac G\chi\,M^{a+\frac13}\right)^{-\frac1{1-b}}\frac{M^{\frac13}}{\chi }\,\sqrt{MF\,}\,.$$
Then for $T>\tau_f$, we have $Z\le\zeta(1)$, which means
$$\Xint-_0^Tdt\int_{\R^3}\rho^{\gamma+\frac13}dy\le c\mu =c\left(\frac G\chi\,M^{a+\frac13}\right)^{\frac1{1-b}}.$$
This completes the proof of Theorem \ref{th:selfmono}.

\section{Self-gravitating gas (III): $\gamma=\frac43$}\label{s:wd}

\subsection{Preliminaries}

 In this section, we wish to establish as sharp as possible estimates. Therefore we use the best constant $C_4'$ in (\ref{eq:FIhom}), as well as the optimal constants in Hardy-Littlewood-Sobolev inequalities, established in  \cite{FrLi,Lieb}. The former is known with a good accuracy:
$$\frac1{2(9\pi)^{\frac13}}\le C'_4\le\frac13\left(\frac2{\pi^2}\right)^{\frac13}.$$
The upper bound is (\ref{eq:Cprmn}) with $n=4$. The lower bound is obtained by choosing $S={\bf1}_UI_4$ where $U=(0,T)\times B_3$ is a tin can. The ratio between both bounds is about $1.193$.

 The general form of LHS inequalities is\footnote{Notice that the case where $r=0$, which yields $p=1$, follows directly from Fubini.}
$$\left|\iint_{\R^d\times\R^d}\frac{f(y)g(z)}{|y-z|^r}\,dy\,dz\right|\le
\pi^{\frac r2}\frac{\Gamma(\frac{d-r}2)}{\Gamma(d-\frac{r}2)}\,\left(\frac{\Gamma(d)}{\Gamma(\frac d2)}\right)^{1-\frac rd}\|f\|_p\|g\|_p$$
for $0<r<d$ and 
$$p=\frac{2d}{2d-r}\,.$$
Fixing $d=3$, we are especially interested in the exponents $1$ and $2$~:
$$\left|\iint_{\R^3\times\R^3}\frac{f(y)f(z)}{|y-z|}\,dy\,dz\right|\le\frac{2^{\frac{10}3}}{3\pi^{\frac13}}\|f\|_{\frac65}^2\,,\qquad
\left|\iint_{\R^3\times\R^3}\frac{f(y)f(z)}{|y-z|^2}\,dy\,dz\right|\le(2\pi^2)^{\frac23}\|f\|_{\frac32}^2\,.$$
Combining with H\"older inequalities, we obtain bounds
\begin{equation}\label{eq:CG}
\left|\iint_{\R^3\times\R^3}\frac{f(y)f(z)}{|y-z|}\,dy\,dz\right|\le C_G\|f\|_1^{\frac23}\int_{\R^3}f(y)^{\frac43}dy
\end{equation}
and
\begin{equation}\label{eq:CH}
\left|\iint_{\R^3\times\R^3}\frac{f(y)f(z)}{|y-z|^2}\,dy\,dz\right|\le C_H\|f\|_1^{\frac13}\int_{\R^3}f(y)^{\frac53}dy,
\end{equation}
with unknown sharp constants $C_G,C_H$, satisfying
\begin{equation}
\label{eq:CGCH}
C_G\le\frac{2^{\frac{10}3}}{3\pi^{\frac13}}\, ,\qquad C_H\le (2\pi^2)^{\frac23}.
\end{equation}

\subsection{Proof of Theorem \protect\ref{th:selfqt}}

We may now consider the self-gravitating gas with adiabatic constant $\gamma=\frac43$\,. On the one hand (\ref{eq:lben}) becomes
$$E[\rho,u]\ge\int_{\R^3}\left(\frac12\rho|u|^2+\left(1-\frac{C_GG}{2\chi} M^{\frac23}\right) \rho e\right)\,dy.$$
Therefore, assuming
\begin{equation}
\label{eq:lowM}
M\le M^*:=\left(\frac{2\chi}{C_G G}\right)^{\frac32},
\end{equation}
we have
$$\int_{\R^3}\rho|u|^2dy\le 2E[\rho,u],$$
from which we infer $\|(\rho u)(t)\|_{\cal M}\le \sqrt{2ME\,}\,.$

\bigskip

Our next step is to apply (\ref{eq:FIhom}) applied to $\A$. This yields
$$\chi\int_0^Tdt\int_{\R^3}\rho^{\frac53}dy\le C_4'(2M)^{\frac13}\left(\int_0^Tdt\int_{\R^3}\rho|\nabla_y\phi|\,dy+2\sqrt{2ME\,}\right).$$
Since we have
$$\int_{\R^3}\rho|\nabla_y\phi|\,dy  \le  G\iint_{\R^3\times\R^3}\frac{\rho(y,t)\rho(z,t)}{|z-y|^2}\,dy\,dz ,$$
we obtain
$$\chi\int_0^Tdt\int_{\R^3}\rho^{\frac53}dy\le C_4'(2M)^{\frac13}\left(C_HGM^{\frac13}\int_0^Tdt\int_{\R^3}\rho^{\frac53}dy+2\sqrt{2ME\,}\right).$$
If now
\begin{equation}
\label{eq:lowerM}
M<M_*:=\frac1{\sqrt2}\,\left(\frac{\chi}{C_4'C_HG}\right)^{\frac32},
\end{equation}
then we derive 
$$\int_0^Tdt\int_{\R^3}\rho^{\frac53}dy\le \frac{2^{\frac{11}6}C_4'}{\chi}\,\cdot\,\frac{M^{\frac13}\sqrt{ME\,}}{1-(M/M_*)^{\frac23}}\,.$$
Eventually, we notice that since this upper bound does not depend upon the time interval, the inequality above is valid with $T=+\infty$, whenever the solution is globally defined.

\bigskip

We thus have proved Theorem \ref{th:selfqt}.

\end{document}